\documentclass[11pt,a4paper,reqno]{amsart}
\usepackage[T1]{fontenc}
\usepackage{lmodern}
\ifdefined\pdfglyphtounicode
  \pdfglyphtounicode{parenleftbig}{0028}
  \pdfglyphtounicode{parenrightbig}{0029}
  \pdfglyphtounicode{parenleftBig}{0028}
  \pdfglyphtounicode{parenrightBig}{0029}
  \pdfglyphtounicode{summationtext}{2211}
  \pdfglyphtounicode{summationdisplay}{2211}
  \pdfglyphtounicode{circleplustext}{2A01}
  \pdfglyphtounicode{circleplusdisplay}{2A01}
  \pdfglyphtounicode{hatwide}{005E}
  \pdfglyphtounicode{hatwider}{005E}
  \pdfglyphtounicode{hatwidest}{005E}
  \pdfglyphtounicode{mapsto}{007C}
\fi
\usepackage{amsmath,amssymb,amsthm}
\usepackage[hmargin=26mm,vmargin=25mm,headsep=6mm]{geometry}
\usepackage[expansion=false]{microtype}
\usepackage{tikz}
\usetikzlibrary{arrows.meta}
\usepackage[hidelinks,pdfusetitle]{hyperref}

\numberwithin{equation}{section}
\newtheorem{theorem}{Theorem}[section]
\newtheorem{corollary}[theorem]{Corollary}
\newtheorem{lemma}[theorem]{Lemma}
\newtheorem{proposition}[theorem]{Proposition}
\newtheorem{example}[theorem]{Example}
\newcommand{\PP}{\mathbb P}
\newcommand{\A}{\mathbf A}
\newcommand{\cO}{\mathcal O}
\newcommand{\cC}{\mathcal C}
\newcommand{\cX}{\mathcal X}
\newcommand{\cE}{\mathcal E}
\newcommand{\cF}{\mathcal F}
\newcommand{\cQ}{\mathcal Q}
\newcommand{\red}{\mathrm{red}}
\DeclareMathOperator{\Hom}{Hom}

\DeclareMathOperator{\ev}{ev}
\DeclareMathOperator{\Bl}{Bl}
\DeclareMathOperator{\Supp}{Supp}
\definecolor{basecurve}{HTML}{184C90}
\definecolor{generalcurve}{HTML}{087869}
\definecolor{exceptional}{HTML}{794599}
\definecolor{marking}{HTML}{BA421B}
\definecolor{ink}{HTML}{1A344E}
\tikzset{
  family/.style={x=1cm,y=1cm,>=Stealth,font=\small,line cap=round,
    line join=round,every node/.style={inner sep=1.6pt}},
  surface/.style={draw=ink!55,fill=ink!2,line width=.4pt},
  branch/.style={draw=exceptional,line width=1.15pt},
  maincurve/.style={draw=basecurve,line width=1.25pt},
  markline/.style={draw=marking,line width=.95pt},
  nodept/.style={circle,fill=ink,draw=white,line width=.35pt,inner sep=1.53pt},
  valuept/.style={nodept,fill=marking,inner sep=1.72pt}
}

\title{Very free curves on smooth open varieties}
\date{}
\author{Jie Xu and Zheng Xu}

\address{Beijing International Center for Mathematical Research(BICMR), Peking University, Beijing, China, 100871}
\email{jiexu@bicmr.pku.edu.cn}

\address{Department of Mathematics, Southern University of Science and Technology (SUSTech), 1088 Xueyuan Rd, Nanshan District, Shenzhen, Guangdong, China, 518055}
\email{xuz6@sustech.edu.cn}

\begin{document}

\begin{abstract}
Let $U$ be a smooth quasi-projective variety over an algebraically closed field. We prove
that if $U$ contains a very free curve, then every morphism from a
finite subscheme of $\PP^1$ to $U$ extends to a very free curve.
\end{abstract}

\maketitle
\markboth{Very free curves on smooth open varieties}
         {Very free curves on smooth open varieties}

\section{Introduction}

Let $k$ be an algebraically closed field and $U$ a smooth  quasi-projective variety over $k$. A morphism $h\colon\PP^1\to U$ is \emph{very free} if $h^*T_U$
is ample. We say that $U$ is \emph{separably rationally connected}
if it contains a very free curve, and
\emph{strongly separably rationally connected} if a very free
curve passes through every $y\in U(k)$.

If $U$ is projective and separably rationally connected, a very free
curve passes through any finite points by \cite[Theorem~2.1]{KMM92}.
Kollár raised the question for quasi-projective varieties in \cite[IV.3.9.5]{Kol96}. In this paper, we confirm this question.

\begin{theorem}\label{thm:main}
Let $U$ be a smooth separably rationally connected quasi-projective variety over $k$. For distinct
$p_1,\ldots,p_r\in\PP^1(k)$ and arbitrary $y_1,\ldots,y_r\in U(k)$,
$r\ge1$, there is a very free $g\colon\PP^1\to U$ with $g(p_i)=y_i$
for all $i$.
\end{theorem}

In particular, separable rational connectedness and strong separable rational
connectedness are equivalent for $U$. This, together with \cite[Corollary 1.2]{Xu26}, implies the following result.

\begin{corollary}\label{cor:fano-src}
    Let $X$ be a klt complex Fano variety. Then $X_{\mathrm{reg}}$ is strongly rationally connected.
\end{corollary}

Corollary \ref{cor:fano-src} was known for surfaces by \cite{Xu12}. We can also prescribe jets.

\begin{corollary}\label{cor:jets}
Assume that $U$ is a smooth separably rationally connected quasi-projective variety over $k$. Let $F\subset\PP^1$
be a nonempty finite subscheme and $\tau\colon F\to U$ a morphism.
For any integer $m\ge1$ there is a morphism $g\colon\PP^1\to U$
extending $\tau$, separable onto its image, with every line summand of
$g^*T_U$ of degree at least $m$.
\end{corollary}

\subsection*{Outline of the proof}
Let $B$ and $C$ be two copies of $\PP^1$. Fix $p\in B(k)$,
$y\in U(k)$ and a very free $h\colon C\to U$ with $x=h(0)\ne y$.
We seek a very free $g\colon B\to U$ with $g(p)=y$.

\smallskip
\noindent \textbf{Step 1.} In this step, we construct a family of
pointed curves with constant marked value $y$. Deformations of $h$
fixing $x$ move $h(\infty)$ in a dense open subset of $U$ which
may miss $y$. Let $Y$ be a projective compactification of $U$ with
Cartier boundary $D$. Properness of the stack of stable maps to $Y$
gives a family $\rho\colon\cC\to T$ over a smooth pointed curve $(T,o)$,
with sections $\Sigma_0,\Sigma_\infty$ of $\rho$ and a map
$f\colon\cC\to Y$ such that $f\circ\Sigma_0=x$ and
$f(r)=y$ for $r=\Sigma_\infty(o)\in\cC_o$.

Only $r$ on $\Sigma_\infty(T)$ is known to map to $y$.
We choose a pencil on $\cC$ with simple base point $r$ and with
$\cC_o$ and $\Sigma_0(T)$ in the member over $0$. On the blowup
$\beta\colon\widehat\cC\to\cC$ at $r$, the pencil defines
$q\colon\widehat\cC\to\PP^1_a$. The restriction of $q$ to the
exceptional curve $R$ of $\beta$ is an isomorphism. Its inverse
is a section of $q$ on which $f\circ\beta$ has constant value $y$.

For $a\ne0$, $\rho\circ\beta$ identifies $q^{-1}(a)$ with $T$,
which need not be rational. We use $(T,o)$ as an \'etale neighborhood
of $(B,p)$. Proposition~\ref{prop:family} gives a family
$\pi\colon W\to\A^1_a$ by blowing up $B\times\A^1_a$ over $(p,0)$.
The general fiber is $B$ and $W_0=B_0+J$, where $B_0\simeq B$ and
$J$ is exceptional. The strict transform $\sigma$ of
$\{p\}\times\A^1_a$ is a section of $\pi$ meeting $J$.
The maps $(f\circ\beta)|_{q^{-1}(a)}$ for $a\ne0$ extend to
$\varphi\colon W'\to Y$ on an \'etale neighborhood of $J$ and
$\sigma$, with $\varphi|_\sigma=y$ and $\varphi|_{B_0\cap J}=x$.

\smallskip
\noindent \textbf{Step 2.} In this step, we extend $\varphi|_J$ to
$W_0$ and deform the extension while fixing $y$. On $B_0$ we use
$h\circ\nu$ for a finite cover $\nu\colon B_0\to C$. Increasing
$\deg\nu$ affects only $B_0$. To obtain positivity on $J$ we blow
up $W\times Y$ along the graph of $\varphi|_A$ for a thickening
$A$ of $J$ with $\cO_J(-A)$ a high power of an ample line bundle.

Let $\ell\colon\cX\to W$ be the projection from this blowup.
Since $\varphi(J)$ may meet the singular locus of $Y$, we choose
$\varphi$ in Step 1 to factor through the Nash blowup of $Y$.
The resulting locally free quotient of $\varphi^*\Omega^1_{Y/k}$
gives smoothness of $\ell$ along the lifted graph over $J$
(Lemma~\ref{lem:graph}).

When $\nu^*[0]=(J+A)|_{B_0}$, the maps $h\circ\nu$ and $\varphi$
agree on $B_0\cap(J+A)$, so their lifts agree on $B_0\cap J$ and
give a section $s_0$ of $\ell$ over $W_0$. The twist by $-A$ makes
$\cE=s_0^*T_{\cX/W}$ positive on $J$, and the choice of $\nu$ keeps
$\cE$ positive on $B_0$. Thus $H^1(W_0,\cE(-2\sigma(0)))=0$.

Deforming $s_0$ and projecting to $Y$ gives $g$ with $g(p)=y\in U$.
Thus $g^*D$ is effective. Its degree is zero by Lemma~\ref{lem:contact}
and constancy of degree. Hence $g(B)\subset U$, and semicontinuity gives
very freeness. The construction works for all $p_i$ simultaneously.

\subsection*{Acknowledgements}

J.X. first learned this problem from joint work with Dasheng Wei and Yi Zhu, in which they studied integral points on the smooth locus of certain singular del Pezzo surfaces over number fields. J.X. also benefited from discussions with Yang Cao and Dasheng Wei about the relation between strong approximation off the empty set and strong rational connectedness. Z.X. would like to thank Chenyang Xu for bringing Theorem \ref{thm:main} to his attention and for his important encouragement.

After we sent the manuscript to Zhiyu Tian, he informed us that he and Jason Starr had independently used related methods to develop a local–global principle for deformations and applied it to prove weak approximation, in arbitrary characteristic, for smooth projective separably rationally connected varieties over $k(\Gamma)$, where $\Gamma$ is a smooth projective curve over $k$ (see also \cite[Remark 2.3]{CT26}). We thank them for kindly sharing their unpublished manuscript with us.

J.X. would like to thank Zhiyu Tian for his constant support and helpful discussions.
Z.X. is supported by start-up and matching funds (Y01286160) from the Southern University of Science and Technology (SUSTech).

\subsection*{AI disclosure}

This project began with our discussions on how to prove Corollary \ref{cor:fano-src} based on \cite{Xu26}, following the strategy in \cite{Xu12}. We came up with the idea of using blowups to obtain a new deformation parameter for curves. While exploring some concrete examples, we first considered Fano complete intersections, hoping to parametrize the original family of very free curves by a rational curve in the universal family. With this idea and the help of GPT 6.3, we obtained a proof of Theorem \ref{thm:main}. We then asked GPT 6.3 to generate several different proofs. Initially, we obtained a proof only in characteristic zero. However, we realized that most of the argument should be independent of the characteristic. We therefore asked GPT 6.3 to identify the steps where the characteristic-zero assumption was used and to modify them accordingly. This eventually led to a proof in arbitrary characteristic. However, none of these proofs was intuitive enough or sufficiently algebraic-geometric for us. We decided to write down a sketch of the proof as we envisioned it, with some pictures drawn on paper, and asked GPT 6.3 to convert it into a detailed proof. We then worked interactively with GPT 6.3 to turn it into a fully algebraic-geometric proof.

\section{A family of pointed rational curves}\label{sec:family}

In this section, we construct a degeneration of $B=\PP^1$ with
marks $p_1,\ldots,p_r$. In the reduced special fiber a tree of
rational curves meets $B$ at each $p_i$. The map on the $i$-th
tree takes the prescribed value $y_i$ at the mark. At the points
of attachment all these maps take a common value $x$.

\subsection{Specialization of a marked value}\label{subsec:ev}
We first consider one prescribed value $y\in U(k)$. If
$h\colon C=\PP^1\to U$ is very free, deformations of $h$ fixing
$h(0)$ move $h(\infty)$ in an open subset of $U$. This open set
need not contain $y$. As in \cite[proof of Proposition~3.8]{Xu12},
we allow the curve to become reducible in order to specialize
the second marked value to $y$.

\begin{lemma}\label{lem:specialize}
Let $h\colon C=\PP^1\to U$ be a nonconstant very free curve,
$x=h(0)$ and $y\in U(k)$. For any projective compactification $Y$
of $U$, there is a family of two-pointed stable maps of genus zero
over a smooth pointed curve $(T,o)$,
\begin{equation*}
 \rho\colon\cC\to T,\qquad \Sigma_0,\Sigma_\infty\colon T\to\cC,
 \qquad f\colon\cC\to Y,
\end{equation*}
such that $f\circ\Sigma_0=x$ and $f(\Sigma_\infty(o))=y$.
For $s\ne o$ the curve $\cC_s$ is smooth and $f(\cC_s)\subset U$.
\end{lemma}

\begin{proof}
For a projective embedding of $Y$, we write $d=\deg h^*\cO_Y(1)$.
The maps of degree $d$ from $C$ to $U$ form an open subscheme
of $\Hom_d(C,Y)$ since $C$ is proper. This open subscheme is smooth
at $[h]$ by \cite[Theorem~6.8]{Deb16}, as $Y$ is smooth along
$h(C)$ and $H^1(C,h^*T_U)=0$.

We consider evaluation at the two marked points $0,\infty\in C$,
\begin{equation*}
 (\ev_0,\ev_\infty)\colon\Hom_d(C,U)\longrightarrow U\times U,\qquad
 [g]\longmapsto(g(0),g(\infty)).
\end{equation*}
Its differential at $[h]$ is the restriction map
$H^0(C,h^*T_U)\to T_xU\oplus T_{h(\infty)}U$
\cite[\S6.11]{Deb16}. Very freeness gives
$H^1(C,h^*T_U(-[0]-[\infty]))=0$, so this restriction is
surjective. Thus $(\ev_0,\ev_\infty)$ is smooth at $[h]$. By base
change, $\ev_\infty\colon\ev_0^{-1}(x)\to U$ is smooth at $[h]$
and its image contains a dense open subset of $U$.

To take a limit as the second marked value approaches $y$,
we use the proper Artin stack
$\overline{\mathcal M}_{0,2}(Y,d)$ with evaluations $\ev_1,\ev_2$
\cite[Theorem~2.8 and \S2.5]{AO01}. We denote by
$\mathcal H\subset\ev_1^{-1}(x)$ the open locus of maps from smooth
curves into $U$.
Every $[g]\in\ev_0^{-1}(x)$ gives such a map with marks $0,\infty$.
Thus $\ev_2(\mathcal H)$ is dense in $Y$ and
$\ev_2(\overline{\mathcal H})=Y$ by properness.

It remains to realize this specialization over a curve. A smooth
presentation $V\to\overline{\mathcal H}$ has a closed point $v$
above $y$, and the inverse image $V^\circ$ of $\mathcal H$ is
dense since the presentation is open. If $v\in V^\circ$, the
constant family over $\A^1$ suffices. Otherwise, on an irreducible
component $Z$ through $v$ in an affine neighborhood of $v$, the
closed subset $Z\setminus V^\circ$ has dimension less than $\dim Z$.
Hence $\dim Z-1$ general hyperplanes through $v$ cut out a curve
on $Z$ meeting $Z\setminus V^\circ$ in finitely many points.
The desired family is the pullback to the normalization of a curve
component through $v$, near a point $o$ over $v$.
\end{proof}

\subsection{A pencil through the marked point}\label{subsec:pencil}
In Lemma~\ref{lem:specialize}, only the point $r=\Sigma_\infty(o)$
of the second section is known to map to $y$. To obtain a family
with a section mapping to $y$, we use a pencil on $\cC$ through
$r$. The exceptional curve over $r$ will be the section of this pencil mapping to y.

\begin{lemma}\label{lem:projection}
Let $h\colon C=\PP^1\to U$ be very free and $y\in U(k)$ distinct
from $x=h(0)$. There are a smooth pointed curve $(T,o)$, an
\'etale map $t\colon T\to\A^1$ with $t^{-1}(0)=\{o\}$ and a
morphism $\Phi\colon(T\times\PP^1_a)\setminus\{(o,0)\}\to U$
such that
\begin{equation}\label{eq:values}
 \Phi(s,0)=x\quad(s\ne o),\qquad \Phi(o,a)=y\quad(a\ne0).
\end{equation}
\end{lemma}

\begin{proof}
For the family $\rho\colon\cC\to T$ with map $f\colon\cC\to Y$
of Lemma~\ref{lem:specialize}, we need a coordinate $z$ on the
smooth fibers with zero at $\Sigma_0$ and pole at $\Sigma_\infty$
such that $1/z$ cuts out $\Sigma_\infty$ near $r=\Sigma_\infty(o)$.
The pole determines the line bundle $L=\cO_{\cC}(\Sigma_\infty(T))$
and its canonical section $v$.

On a fiber $\cC_s$ the point $r_s=\Sigma_\infty(s)$ is smooth.
Writing $L_s=L|_{\cC_s}$, we have an exact sequence
\begin{equation*}
 0\longrightarrow\cO_{\cC_s}\xrightarrow{\,v\,}L_s
 \longrightarrow L_s|_{r_s}\longrightarrow0.
\end{equation*}
As $\cC_s$ has arithmetic genus zero, $H^1(\cC_s,L_s)=0$ and
evaluation of $H^0(\cC_s,L_s)$ at $r_s$ is surjective with kernel
spanned by $v|_{\cC_s}$. Since $v(\Sigma_0(s))\ne0$, evaluation
at both marks induces an isomorphism
$\rho_*L\simeq\Sigma_0^*L\oplus\Sigma_\infty^*L$ by cohomology and
base change \cite[Tag~0B9S]{Sta}. After shrinking $T$ about $o$,
a generator of the second summand gives a section $u$ of $L$
vanishing along $\Sigma_0$ and nowhere zero along $\Sigma_\infty$.
Thus $z=u/v$ has the required property.

To make the member through $\Sigma_0$ contain the special fiber,
we multiply $u$ by a local parameter $t$ at $o$. After shrinking
$T$, the map $t\colon T\to\A^1$ is \'etale with $t^{-1}(0)=\{o\}$.
The pencil $[tu:v]$ has the single base point $r$. Near $r$ it is
given by $[t:v/u]$, where $t,v/u$ form a regular system of parameters.
Thus blowing up $r$ resolves the pencil, and its parameter $a=tz$
restricts to a coordinate on the exceptional curve $R$.

On the blowup $\beta\colon\widehat\cC\to\cC$, the pencil and
$\rho\circ\beta$ give a morphism
$\gamma\colon\widehat\cC\to T\times\PP^1_a$. It is an isomorphism
over $T\setminus\{o\}$ since $z$ has degree one on each smooth
fiber. Over $o$ it contracts the strict transform $F'$ of $\cC_o$
to $(o,0)$ and maps $R$ isomorphically onto $\{o\}\times\PP^1_a$.
Thus away from $(o,0)$ the morphism $\gamma$ is proper and
quasi-finite, hence an isomorphism by birationality and normality.

On $(T\times\PP^1_a)\setminus\{(o,0)\}$ the composite
$\Phi=f\circ\beta\circ\gamma^{-1}$ has image in $U$.
Indeed, for $s\ne o$ the isomorphism $\cC_s\simeq\PP^1_a$ identifies
$\Phi(s,-)$ with $f|_{\cC_s}$ and sends $\Sigma_0(s)$ to $0$.
Thus $\Phi(s,0)=x$. For $a\ne0$ we have
$\gamma^{-1}(o,a)\in R$, so $\Phi(o,a)=f(r)=y$.
\end{proof}

The left plane uses the coordinates $(t,z)$. For $c\in k^\times$
the strict transform of the member $tu=cv$ meets $R$ at $a=c$.

\begin{center}
\begin{tikzpicture}[family]
  \draw[->] (0,.25)--(3.62,.25) node[right] {$t$};
  \draw (.32,.25)--(.32,1.94);
  \node[right] at (.38,1.15) {$z=u/v$};
  \draw (0,1.94)--(3.58,1.94);
  \draw[dashed] (1.77,-.12)--(1.77,2.24);
  \node[above] at (.66,2.02) {$\Sigma_\infty$};
  \node[above right,marking] at (1.93,2.02) {$r\mapsto y$};
  \node[below] at (1.77,-.13) {$t=0$};
  \node[above] at (2.69,.30) {$\Sigma_0\mapsto x$};
  \node[above] at (.97,.30) {$z=0$};
  \draw[generalcurve] (1.77,1.94) .. controls (2.32,1.37) and
    (2.88,1.07) .. (3.58,.96);
  \node[above,generalcurve] at (3.03,1.39) {$tu=cv$};
  \node[valuept] at (1.77,1.94) {};
  \draw[->>] (5.74,1.72)--(3.83,.84)
    node[midway,above,sloped] {$\beta$}
    node[midway,below,sloped] {$R\mapsto r$};
  \draw[ink] (5.62,.54)--(8.59,.54);
  \draw[markline] (6.83,.54)--(6.83,2.46);
  \node[below] at (7.96,.45) {$F'$};
  \draw[generalcurve] (5.95,1.42)--(8.44,1.42);
  \node[left,marking] at (6.72,1.98) {$R\simeq\PP^1_a$};
  \node[right,marking] at (7.10,1.97) {$R\mapsto y$};
  \node[nodept] at (6.83,2.46) {};
  \node[right] at (6.95,2.46) {$\infty$};
  \node[valuept] at (6.83,1.42) {};
  \node[below right,generalcurve] at (6.95,1.4) {$a=c$};
  \node[nodept] at (6.83,.54) {};
  \node[below left] at (6.87,.44) {$a=0$};
  \draw[->>] (8.90,1.77)--(10.76,.99)
    node[midway,above,sloped] {$\gamma$}
    node[midway,below,sloped] {$F'\mapsto (o,0)$};
  \draw[->] (11.22,.25)--(14.47,.25) node[right] {$t$};
  \draw[markline,->] (11.94,-.12)--(11.94,2.22) node[above] {$a$};
  \draw[generalcurve] (11.32,1.49)--(14.52,1.49);
  \node[below,generalcurve] at (13.36,1.45) {$a=c\ne0$};
  \node[above right,marking] at (12.01,1.55) {$(o,c)\mapsto y$};
  \node[left,marking] at (11.91,.93) {$t=0$};
  \node[below] at (13.31,.16) {$\Phi(s,0)=x$};
  \node[valuept] at (11.94,1.49) {};
  \draw[fill=white] (11.94,.25) circle (2.2pt);
\end{tikzpicture}
\end{center}

\subsection{Blowups over the marked points}\label{subsec:surface}
For a fixed $a\ne0$, the map $s\mapsto\Phi(s,a)$ has value $y$
at $o$. Its domain $T$ need not be rational. However, via the
\'etale coordinate $t$ we may regard $T$ as an \'etale neighborhood
of any given point of $B$. This allows us to perform the point
blowups on $B\times\A^1_a$ while keeping the maps in \'etale
neighborhoods of the marks.

\begin{proposition}\label{prop:family}
Let $p_1,\ldots,p_r$ be distinct $k$-points of $B=\PP^1$, $r\ge1$,
and $y_1,\ldots,y_r\in U(k)$. Assume that $h\colon C=\PP^1\to U$
is very free with $x=h(0)\notin\{y_1,\ldots,y_r\}$.
For every projective compactification $Y$ of $U$ there is a
sequence of point blowups
$\mu\colon W\to S=B\times\A^1_a$ over $o_i=(p_i,0)$ with the
following properties.

The morphism $\pi=\operatorname{pr}_a\circ\mu$ is flat and
projective. Its fibers are
\begin{equation}\label{eq:fiber}
 W_a\simeq B\quad(a\ne0),\qquad
 W_0=B_0+J,\qquad J=\sum_E\operatorname{ord}_E(a)E,
\end{equation}
where $B_0\simeq B$ is the strict transform of $B\times\{0\}$
and $E$ runs through the exceptional curves. The strict transforms
of $\{p_i\}\times\A^1$ are disjoint sections $\sigma_i$ of $\pi$
meeting $J$ at smooth points of $W_0$ outside $B_0$.

There are an \'etale morphism $\eta\colon W'\to W$ and a morphism
$\varphi\colon W'\to Y$ such that $\eta$ is an isomorphism
over each $\sigma_i$ and over every effective exceptional divisor
$M$ on $W$. Under these identifications,
\begin{equation}\label{eq:axes}
 \varphi|_{\sigma_i}=y_i,\qquad
 \varphi|_{\eta^{-1}(B_0)}=x,\qquad
 \varphi(W'\setminus J)\subset U .
\end{equation}
In particular, $\varphi$ is constant with value $x$ on
the scheme $B_0\cap M$.
\end{proposition}

\begin{proof}
For each $i$, Lemma~\ref{lem:projection} applied to $h,y_i$
gives a pointed curve $(T_i,b_i)$ with an \'etale coordinate $t_i$.
An affine chart of $B$ identifying $p_i$ with $0$ gives an
\'etale map $T_i\to B$ via $t_i$. After shrinking $T_i$, the
fiber over $p_i$ is $\{b_i\}$ and the image misses the other
$p_j$. On $S_i=T_i\times\A^1_a$ the map of the lemma is
\begin{equation*}
 \Phi_i\colon S_i\setminus\{(b_i,0)\}\longrightarrow U\subset Y.
\end{equation*}
On $(T_i\setminus\{b_i\})\times\{0\}$ the map $\Phi_i$ is
constant with value $x$, and on $\{b_i\}\times(\A^1\setminus\{0\})$
it is constant with value $y_i$ by \eqref{eq:values}.
Since $x\ne y_i$, the map does not extend across $(b_i,0)$.
As $S_i$ is a smooth surface and $Y$ is proper, finitely many
point blowups over $(b_i,0)$ make $\Phi_i$ regular
\cite[Tag~0C5H]{Sta}.

The first blowup of $S_i$ is the pullback of the blowup of $S$
at $o_i$, since blowups commute with flat base change
\cite[Tag~0805]{Sta}. The induced map on exceptional curves is an
isomorphism. Hence the next center corresponds to a unique point
over $o_i$. The same argument applies at each blowup, since the
fibers over $(b_i,0)$ and $o_i$ remain isomorphic. As the $o_i$
are distinct, we obtain a single morphism $\mu\colon W\to S$.

The extensions of the $\Phi_i$ define $\varphi$ on the \'etale
neighborhood $W'=\coprod_i(W\times_S S_i)$ of the marked sections.
Separatedness of $Y$ gives \eqref{eq:axes} on the strict transforms.
Moreover, $\coprod_i S_i\to S$ is an isomorphism over each
$\{p_i\}\times\A^1$, hence over every infinitesimal neighborhood
of $o_i$ by formal \'etaleness. The map $M\to S$ factors through
a thickening of $\{o_1,\ldots,o_r\}$, so $W'\times_W M\simeq M$.

The integral surface $W$ dominates the smooth curve $\A^1$, so
$\pi$ is flat. Pullback of $a=0$ gives \eqref{eq:fiber}. The first
blowup over $o_i$ separates $\sigma_i$ from $B_0$. Since
$d\pi\circ d\sigma_i$ is the identity and $W$ is smooth, $W_0$
is smooth at $\sigma_i(0)$.
\end{proof}

\begin{example}\label{ex:conics}
Take affine coordinates $t$ on $B$ and $z$ on $C$, with $t(p)=0$.
For $t\ne0$ the conic $f_t(z)=[z^2:z:t]$ in $U=Y=\PP^2$ satisfies
$f_t(0)=x=[0:0:1]$ and $f_t(\infty)=y=[1:0:0]$. The map $h=f_1$
is very free by the Euler sequence. Setting $a=tz$ gives
$\Phi(t,a)=[a^2:at:t^3]$.

Blow up $o=(p,0)$. In the chart $t=aw$ the map is $[1:w:aw^3]$
and the marked section $\sigma$ is given by $w=0$. In the chart
$a=tz$ the map is $[z^2:z:t]$. Its only base point is the crossing
$t=z=0$ of the two branches of $a=0$. Blowing up this point resolves
$\Phi$, with charts
\begin{equation*}
 \begin{aligned}
  z=tv &\quad\Longrightarrow\quad a=t^2v, &\qquad \varphi&=[tv^2:v:1],\\
  t=zu &\quad\Longrightarrow\quad a=z^2u, &\qquad \varphi&=[z:1:u].
 \end{aligned}
\end{equation*}
Thus $W_0=B_0+E_1+2E_2$, since $a$ vanishes to order two along
the second exceptional curve $E_2$. The diagram shows how the
blowups replace $o$ by the chain $E_1\cup E_2$. The strict transform
$E_1$ of the first exceptional curve contains the limit $p_0$ of
$p_a=\sigma(a)$. We write $q=E_2\cap B_0$.

\begin{center}
\begin{tikzpicture}[family]
  \path[surface] (0,0)--(5.84,0)--(6.14,3.98)--(.30,3.98)--cycle;
  \path[surface] (8.32,0)--(12.13,0)--(12.43,3.98)--(8.62,3.98)--cycle;
  \node[ink] at (.70,4.26) {$W$};
  \node[ink] at (9.98,4.28) {$S=B\times\A^1_a$};
  \node[ink] at (14.42,4.26) {$\A^1_a$};
  \draw[ink,->>] (1.13,4.28) .. controls (4.65,5.50) and (10.37,5.48) ..
    (14.00,4.28) node[pos=.54,above] {$\pi=\operatorname{pr}_a\circ\mu$};
  \draw[markline] (1.21,.68)--(1.21,3.82);
  \node[right,marking] at (1.28,3.65) {$\sigma$};
  \draw[generalcurve,line width=1pt] (.54,3.24)--(5.77,3.24);
  \node[generalcurve,above] at (4.20,3.28) {$W_a\simeq B$};
  \node[valuept] at (1.21,3.24) {};
  \node[below right] at (1.23,3.20) {$p_a$};
  \draw[branch] (.61,2.74)--(4.21,1.54);
  \draw[branch] (2.71,2.74)--(4.01,.14);
  \draw[maincurve] (2.23,.68)--(5.61,.68);
  \node[nodept] at (3.13,1.90) {};
  \node[nodept] at (3.74,.68) {};
  \node[valuept] at (1.21,2.54) {};
  \node[below left] at (1.19,2.50) {$p_0$};
  \node[below left] at (3.68,.63) {$q$};
  \node[above,exceptional] at (2.18,2.27) {$E_1$};
  \node[right,exceptional] at (3.60,1.10) {$2E_2$};
  \node[above,basecurve] at (5.06,.76) {$B_0$};
  \node[ink] at (1.76,.35) {$J=E_1+2E_2$};
  \draw[->>,ink] (6.22,2.00)--(8.17,2.00) node[midway,above] {$\mu$}
    node[midway,below] {$J\mapsto o$};
  \draw[markline] (9.46,.28)--(9.46,3.80);
  \draw[generalcurve,line width=1pt] (8.82,3.24)--(12.09,3.24);
  \node[above,generalcurve] at (10.95,3.28) {$B\times\{a\}$};
  \node[valuept] at (9.46,3.24) {};
  \node[right,marking] at (9.64,1.99) {$\{p\}\times\A^1_a$};
  \draw[maincurve] (8.69,.68)--(11.92,.68);
  \node[basecurve,above] at (10.90,.76) {$B\times\{0\}$};
  \node[nodept] at (9.46,.68) {};
  \node[below right] at (9.49,.57) {$o=(p,0)$};
  \draw[ink,->>] (12.59,2.00)--(14.05,2.00) node[midway,above] {$\operatorname{pr}_a$};
  \draw[ink] (14.42,.08)--(14.42,3.98);
  \fill[generalcurve] (14.42,3.24) circle(1.8pt) node[right] {$a$};
  \fill[basecurve] (14.42,.68) circle(1.8pt) node[right] {$0$};
\end{tikzpicture}
\end{center}
\end{example}

\section{Deformation of the map on the special fiber}\label{sec:proof}

In this section, we extend the map on $J$ to $W_0=B_0+J$ and
deform it with the marked values fixed. We first compute the degree
of the map against the boundary. This degree will be used to show
that the deformed curve lies in $U$.

\subsection{Gluing along the exceptional divisor}\label{subsec:special}
Blowing up the reduced boundary of a projective closure of $U$
gives a compactification $Y$ with $Y\setminus U=\Supp D$ for an
effective Cartier divisor $D$. Let $p_i,y_i,h$ be as in
Proposition~\ref{prop:family}. We consider a family $\pi\colon W\to\A^1$
and maps $\eta\colon W'\to W$ and $\varphi\colon W'\to Y$ satisfying
the conclusions of that proposition. We identify every effective
exceptional divisor on $W$ with its pullback to $W'$.

The map $\varphi|_J$ already has the prescribed values at the marks.
By \eqref{eq:axes} it is constant with value $x=h(0)$ on the
scheme $B_0\cap J$. Thus we can extend it to $W_0$ by $h\circ\nu$
on $B_0$ provided the map $\nu\colon B_0\to C$ sends $B_0\cap J$
to $0$. For the blowup of the graph we will need the same agreement
on a thickening of $B_0\cap J$.

\begin{lemma}\label{lem:contact}
For every effective exceptional divisor $M\ge J$ there is a finite
map $\nu\colon B_0\to C$ such that
\begin{equation}\label{eq:contact}
 \nu^*[0]=M|_{B_0}.
\end{equation}
For any such $\nu$, the maps $h\circ\nu$ on $B_0$ and $\varphi$
on $M$ define a morphism $B_0+M\to Y$. Its restriction
$u_0\colon W_0\to Y$ satisfies $\deg u_0^*\cO_Y(D)=0$.
\end{lemma}

\begin{proof}
The divisor $Z=M|_{B_0}$ has positive degree since $B_0$ meets $J$.
On $B_0\simeq\PP^1$ it is linearly equivalent to $(\deg Z)[b]$
for any $b\notin\Supp Z$. A rational function with divisor
$Z-(\deg Z)[b]$ therefore defines a map $\nu$ as in \eqref{eq:contact}.
For every such map, $h\circ\nu$ and $\varphi$ both restrict to $x$
on $Z$ by \eqref{eq:axes}. Hence they glue on the scheme-theoretic
union $B_0\cup M=B_0+M$.

Since $\varphi(W'\setminus J)\subset U$ and
$\varphi|_{\eta^{-1}(B_0)}=x$, the divisor $\varphi^*D$ is
supported on $J$ and disjoint from $\eta^{-1}(B_0)$. It is the
pullback of the divisor $\Delta$ on $W$ with the same exceptional
components and multiplicities. Thus $\Delta\cdot B_0=0$.
The line bundle $u_0^*\cO_Y(D)$ is trivial on $B_0$ and restricts
to $\cO_J(\Delta)$ on $J$. As $W_0$ is principal, additivity of
degree with multiplicities \cite[Tag~0AYW]{Sta} gives
\begin{equation*}
 \deg u_0^*\cO_Y(D)=\Delta\cdot J=\Delta\cdot W_0=0.\qedhere
\end{equation*}
\end{proof}

\begin{example}\label{ex:gluing}
Return to Example~\ref{ex:conics} and take $M=J$ in Lemma~\ref{lem:contact}.
Near $q=B_0\cap E_2$ the equation $a=t^2v$ gives $B_0=(v=0)$
and $J=(t^2=0)$. Hence $\varphi=[tv^2:v:1]$ is constant with
value $x$ on $B_0\cap J=2[q]$. The map $t\mapsto h(t)=[t^2:t:1]$
agrees with $\varphi$ at $q$ but fails to agree on $2[q]$.
The cover $\nu(t)=t^2$ satisfies $\nu^*[0]=2[q]$ and gives
\begin{equation*}
 (h\circ\nu)(t)=[t^4:t^2:1]\equiv[0:0:1]=x\pmod{t^2}.
\end{equation*}
Hence $h\circ\nu$ on $B_0$ and $\varphi$ on $J$ glue to a map
$u_0\colon W_0\to\PP^2$.

The diagram shows the images of the reduced components under $u_0$.
The component $B_0$ maps with degree two onto the conic $h(C)$
given by $X_0X_2=X_1^2$. On $E_1$ the map $[z:1:0]$ parametrizes
the tangent at $y$, and on $E_2$ the map $[0:v:1]$ parametrizes the
tangent at $x=u_0(q)$. The two points $p_0\in E_1$ and $\infty\in B_0$
lie on disjoint components and both map to $y$.

\begin{center}
\begin{tikzpicture}[family]
  \node[ink] at (3.93,2.77) {$(W_0)_{\red}$};
  \node[ink] at (12.14,2.92) {$Y=\PP^2$};
  \draw[markline,dashed] (.87,2.64)--(.87,1.47);
  \node[above,marking] at (.87,2.64) {$\sigma$};
  \draw[branch] (.27,2.42)--(3.87,1.22);
  \draw[branch] (2.37,2.42)--(3.57,.02);
  \draw[maincurve] (1.72,.36)--(5.43,.36);
  \node[nodept] at (2.79,1.58) {};
  \node[nodept] at (3.40,.36) {};
  \node[valuept] at (.87,2.22) {};
  \node[below left] at (.81,2.19) {$p_0$};
  \node[above,exceptional] at (1.75,2.02) {$E_1$};
  \node[right,exceptional] at (3.24,.80) {$E_2$};
  \node[above,basecurve] at (4.97,.44) {$B_0$};
  \node[below left] at (3.32,.33) {$q$};
  \draw[ink,->] (5.85,1.44)--(7.65,1.44) node[midway,above] {$u_0$};
  \draw[branch] (8.14,2.33)--(14.63,2.33);
  \draw[branch] (9.50,.00)--(9.50,2.85);
  \draw[maincurve] (11.77,1.28) ellipse (2.27 and 1.05);
  \node[valuept] at (11.77,2.33) {};
  \node[below] at (11.77,2.27) {$y$};
  \node[nodept] at (9.50,2.33) {};
  \node[nodept] at (9.50,1.28) {};
  \node[left] at (9.42,1.27) {$x$};
  \node[above,exceptional] at (13.78,2.36) {$u_0(E_1)$};
  \node[left,exceptional] at (9.40,.42) {$u_0(E_2)$};
  \node[basecurve] at (11.81,1.10) {$u_0(B_0)=h(C)$};
\end{tikzpicture}
\end{center}
\end{example}

\subsection{Blowing up the graph}\label{subsec:graph}
Increasing $\deg\nu$ increases the degrees of the summands of
$(h\circ\nu)^*T_U$ on $B_0$. The restriction $u_0|_J=\varphi|_J$
is independent of $\nu$, so we need a different way to obtain
positivity on $J$.

If $Y$ is smooth, the normal bundle of the graph of $\varphi$
is $\varphi^*T_Y$. First-order deformations of the graph fixing
its restriction to an effective divisor $A$ are sections of
$\varphi^*T_Y(-A)$. For an exceptional divisor $A$, the restriction
$\cO_J(-A)$ can be ample. This suggests blowing up the graph
over $A$.

The image of $J$ may meet the singular locus of $Y$. In that case
we need a locally free quotient of $\varphi^*\Omega^1_{Y/k}$ of
rank $n=\dim U$. We can arrange this when choosing the family in
Proposition~\ref{prop:family}. Indeed, Let $b\colon N\to Y$ be the Nash blowup of $Y$. Recall that $N$ is the closure of $U$ in the relative Grassmannian
of rank $n$ quotients of $\Omega^1_{Y/k}$
(see \cite[Definition~1.7]{Yas07}).
Thus $N$ is a projective compactification of $U$ with
tautological quotient
\begin{equation}\label{eq:quot}
 b^*\Omega^1_{Y/k}\twoheadrightarrow\cQ,\qquad
 \cQ|_U=\Omega^1_{U/k}.
\end{equation}
Proposition~\ref{prop:family} applied to $N$ gives a map
$\widetilde\varphi\colon W'\to N$. Its composite
$\varphi=b\circ\widetilde\varphi$ satisfies \eqref{eq:axes}, so
Lemma~\ref{lem:contact} applies to this family. From now on we use
this choice of $W$ and $\varphi$.

Pulling back \eqref{eq:quot} by $\widetilde\varphi$ gives an exact
sequence
\begin{equation}\label{eq:kernel}
 0\longrightarrow\mathcal K\longrightarrow
 \varphi^*\Omega^1_{Y/k}\longrightarrow
 \widetilde\varphi^*\cQ\longrightarrow0 .
\end{equation}
Since $\varphi(W'\setminus J)\subset U$, the coherent sheaf
$\mathcal K$ is supported on $J$. Thus the ideal of a sufficiently
large thickening of $J$ annihilates $\mathcal K$.

For an effective divisor $A$ with support $J_{\red}$,
Proposition~\ref{prop:family} identifies $\eta^{-1}(A)$ with $A$.
Thus $\varphi|_A$ has a graph $\Gamma_A$ in $W\times Y$, even
though $\varphi$ is defined only on $W'$. We denote the blowup
and its projections by
\begin{equation*}
 \cX=\Bl_{\Gamma_A}(W\times Y),\qquad
 \ell\colon\cX\to W,\qquad \psi\colon\cX\to Y.
\end{equation*}

We first lift the graph
$i_\varphi=(\mathrm{id}_{W'},\varphi)\colon W'\to W'\times Y$.
Since blowups commute with \'etale base change \cite[Tag~0805]{Sta},
$\cX'=\cX\times_W W'$ is the blowup of $W'\times Y$ along
\begin{equation*}
 \Gamma_A\times_W W'=i_\varphi(A)
 =i_\varphi(W')\cap(A\times Y).
\end{equation*}
If $I$ is the ideal of $i_\varphi(W')$ and $\lambda$ is a local
equation of $A$, the center has ideal $(I,\lambda)$. On the
graph, all functions in $I$ vanish identically, leaving the
single equation $\lambda=0$. Thus the scheme-theoretic inverse
image of the center under $i_\varphi$ is the effective Cartier
divisor $A$ on $W'$. By the universal property of the blowup
\cite[Tag~0806]{Sta}, $i_\varphi$ lifts uniquely to a morphism
$s_\varphi\colon W'\to\cX'$. Since $i_\varphi$ is a section
of the first projection, $s_\varphi$ is a section of
$\ell'\colon\cX'\to W'$.

\begin{lemma}\label{lem:graph}
If $\cO_{W'}(-A)\mathcal K=0$, the morphism $\ell'$ is smooth
along $s_\varphi(W')$ and
\begin{equation*}
 s_\varphi^*\Omega^1_{\cX'/W'}\simeq
 \widetilde\varphi^*\cQ\otimes\cO_{W'}(A).
\end{equation*}
\end{lemma}

\begin{proof}
The conormal sheaf of a section is the pullback of the relative
cotangent sheaf \cite[Tag~0474]{Sta}. We therefore compare $I/I^2$
with $I'/I'^2$, where $I'$ is the ideal of $s_\varphi(W')$ in
$\cX'$. Since $\lambda$ generates the ideal of the center on the
graph, the lift lies in the $\lambda$-chart. In this chart $I'$
is generated by $f/\lambda$ for $f\in I$ \cite[Tag~0804]{Sta}.
For $f\in I^2$ we have $f/\lambda\in I'^2$, so division by the
local equation of $A$ gives a surjection
\begin{equation}\label{eq:divide}
 (I/I^2)\otimes\cO_{W'}(A)\longrightarrow I'/I'^2,\qquad
 [f]\otimes\lambda^{-1}\longmapsto[f/\lambda].
\end{equation}

Under the identification $I/I^2=\varphi^*\Omega^1_{Y/k}$, a local
section $[f]$ of $\mathcal K$ satisfies $\lambda f\in I^2$ by
hypothesis. The chart ring is a subring of the localization at
$\lambda$, so
\begin{equation*}
 f/\lambda=(\lambda f)/\lambda^2\in (\lambda^{-1}I)^2=I'^2.
\end{equation*}
It follows from \eqref{eq:kernel} that \eqref{eq:divide} induces a
surjection $\widetilde\varphi^*\cQ\otimes\cO_{W'}(A)\to I'/I'^2$.
Its kernel is supported on $J$ since the blowup is an isomorphism
off $J$. A locally free sheaf on the smooth surface $W'$ has no
nonzero subsheaf supported on a divisor, so the surjection is an
isomorphism.

At a closed point $v=s_\varphi(w)$, the differential $d\ell'_v$
has a right inverse $d(s_\varphi)_w$. Its kernel is dual to the fiber of
$I'/I'^2$ at $w$, hence has dimension $n$. Since $\cX'$ is
birational to $W'\times Y$ on each component,
\begin{equation*}
 \dim_k T_v\cX'=\dim_k T_wW'+n=2+n=\dim_v\cX'.
\end{equation*}
Thus $\cX'$ is smooth at $v$, and the surjectivity of $d\ell'_v$
gives smoothness of $\ell'$ at $v$.
\end{proof}

For the graph of $u_0\colon W_0\to Y$, the inverse image of
$\Gamma_A$ contains $J_{\red}$, so it is not an effective Cartier
divisor on $W_0$. We lift the graph separately on $J$
and $B_0$. On $J$ we already have $s_\varphi|_J$. For the lift
over $B_0$ to agree with $s_\varphi|_J$ on $B_0\cap J$, each
$f/\lambda$ must vanish there. Before division by $\lambda$, this
requires vanishing on $(J+A)|_{B_0}$, which explains the choice
$M=J+A$ in Lemma~\ref{lem:contact}.

\begin{proposition}\label{prop:lift}
Assume that $\cO_{W'}(-A)\mathcal K=0$ and that
$\nu\colon B_0\to C$ satisfies
\begin{equation}\label{eq:order}
 \nu^*[0]=(J+A)|_{B_0}.
\end{equation}
Then the map $u_0\colon W_0\to Y$ given by $h\circ\nu$ on $B_0$
and $\varphi|_J$ on $J$ lifts to a section $s_0$ of $\ell$ over
$W_0$ with $s_0|_J=s_\varphi|_J$. The morphism $\ell$ is smooth
along $s_0(W_0)$. For $\cE=s_0^*T_{\cX/W}$ we have
\begin{equation}\label{eq:tangent}
 \cE|_J\simeq(\widetilde\varphi|_J)^*\cQ^\vee\otimes\cO_J(-A),
 \qquad \cE|_{B_0}\simeq(h\circ\nu)^*T_U\otimes\cO_{B_0}(-A).
\end{equation}
\end{proposition}

\begin{proof}
By Lemma~\ref{lem:contact} with $M=J+A$, the map $h_B=h\circ\nu$
agrees with $\varphi$ on $B_0\cap(J+A)$, in particular on $B_0\cap A$.
Thus the inverse image of $\Gamma_A$ under the graph of $h_B$
is exactly $A|_{B_0}$. Since $B_0$ is not a component of $A$,
this is an effective Cartier divisor on $B_0$. As above, the graph
lifts to a section $s_B$ of $\ell$ over $B_0$.

Near $B_0\cap J$ we work over $W'$ and still write $B_0$ for its
pullback. For a local section $f$ of the graph ideal $I$ of
$\varphi$, we write $f_B$ for its restriction to the graph of $h_B$.
Since $f_B$ vanishes on $(J+A)|_{B_0}$, we have
\begin{equation*}
 s_B^*(f/\lambda)=\frac{f_B}{\lambda|_{B_0}}
 \in\cO_{B_0}(-J).
\end{equation*}
Here $\lambda|_{B_0}$ is a nonzerodivisor. Since the functions
$f/\lambda$ generate the ideal of $s_\varphi$, the sections $s_B$
and $s_\varphi|_J$ agree on $B_0\cap J$ and glue to $s_0$.

Since smoothness can be checked \'etale locally, Lemma~\ref{lem:graph}
gives smoothness along $s_0(J)$ and the first formula in
\eqref{eq:tangent}. Away from $J$ the blowup is an isomorphism
and $h_B(B_0)\subset U$, so $\ell$ is smooth along $s_0(W_0)$.

It remains to compute $s_B^*T_{\cX/W}$. The ideal $I$ is locally
generated by the differences $f_u=\operatorname{pr}_Y^*u-
\operatorname{pr}_{W'}^*(\varphi^*u)$ for local functions $u$ on $Y$.
In differentials relative to $W'$ we have
$\psi^*du=df_u=\lambda\,d(f_u/\lambda)$. The differentials
$d(f_u/\lambda)$ generate $\Omega^1_{\cX'/W'}$ on the chart.
As $\lambda|_{B_0}$ is a nonzerodivisor, the resulting map
\begin{equation*}
 h_B^*\Omega^1_{U/k}\longrightarrow
 s_B^*\Omega^1_{\cX/W}\otimes\cO_{B_0}(-A)
\end{equation*}
is surjective. Both bundles have rank $n$, so the map is an
isomorphism. Its dual gives the second formula in \eqref{eq:tangent}.
\end{proof}

\subsection{Deformations with fixed values}\label{subsec:deform}
The marked sections of $\pi$ define a divisor $\Sigma=\sum_i\sigma_i(\A^1)$
on $W$, with restriction $P_a=\sum_i[\sigma_i(a)]$ to $W_a$.
The obstruction to deforming $s_0$ with fixed marked values lies in
$H^1(W_0,\cE(-P_0))$. On a smooth fiber, very freeness amounts to
the vanishing of $H^1$ after twisting by the negative of a divisor
of degree two. Since $P_a$ has degree $r\ge1$, it suffices for
both purposes to prove $H^1(W_0,\cE(-2P_0))=0$.

In the formula for $\cE|_J$ in \eqref{eq:tangent}, only the
factor $\cO_J(-A)$ depends on $A$. There is an effective divisor
$A_*$ with support $J_{\red}$ such that $A_*\cdot E<0$ for every
exceptional curve $E$. We construct $A_*$ by induction, starting
with the zero divisor on $S$. At a blowup $\alpha$ with exceptional
curve $E$, the new divisor is $d\alpha^*H+E$, where $H$ is the
divisor on the preceding surface. Its intersection with $E$ is $-1$
and its
intersections with the strict transforms of the earlier exceptional
curves remain negative for $d\gg0$. Hence $\cO_J(-A_*)$ is ample
\cite[Tag~0B5Y]{Sta}.

\begin{lemma}\label{lem:vanish}
For $m\gg0$, the divisor $A=mA_*$ satisfies
$\cO_{W'}(-A)\mathcal K=0$. For every $\nu$ satisfying
\eqref{eq:order}, the section $s_0$ of Proposition~\ref{prop:lift}
then satisfies
\begin{equation*}
 H^1(W_0,\cE(-2P_0))=H^1(W_0,\cE(-P_0))=0,
 \qquad \cE=s_0^*T_{\cX/W}.
\end{equation*}
\end{lemma}

\begin{proof}
The first assertion follows from $\Supp\mathcal K\subset\Supp A_*$.
For $\cF=\cE(-2P_0)$ the decomposition $W_0=B_0+J$ gives the exact
sequence
\begin{equation}\label{eq:split}
 0\longrightarrow\cF|_J(-B_0)\longrightarrow\cF
 \longrightarrow\cF|_{B_0}\longrightarrow0.
\end{equation}
By \eqref{eq:tangent}, the first term is
\begin{equation*}
 \cF|_J(-B_0)\simeq
 (\widetilde\varphi|_J)^*\cQ^\vee(-B_0-2P_0)
 \otimes\cO_J(-mA_*),
\end{equation*}
where only the ample factor depends on $m$. Serre vanishing on
$J$ gives $H^1(J,\cF|_J(-B_0))=0$ for $m\gg0$
\cite[Tag~0B5U]{Sta}.

On $B_0$ the cover $\nu$ varies with $m$. As $P_0$ is disjoint
from $B_0$, the contact condition \eqref{eq:order} gives
\begin{equation*}
 \cF|_{B_0}\simeq (h\circ\nu)^*T_U\otimes\cO_{B_0}(-A)
 \simeq\nu^*\bigl(h^*T_U(-[0])\bigr)\otimes\cO_{B_0}(J).
\end{equation*}
Very freeness of $h$ implies that $h^*T_U(-[0])$ is globally
generated. Its pullback remains globally generated even if $\nu$
is inseparable. Since $J\cdot B_0>0$, we obtain
$H^1(B_0,\cF|_{B_0})=0$. Thus \eqref{eq:split} yields
$H^1(W_0,\cF)=0$. The other vanishing follows because
$\cE(-P_0)/\cF$ has finite support.
\end{proof}

\begin{proof}[Proof of Theorem~\ref{thm:main}]
We may assume $\dim U>0$. A very free $h\colon C\to U$ is then
nonconstant, so after reparametrization $h(0)\notin\{y_1,\ldots,y_r\}$.
In the construction of Subsection~\ref{subsec:graph},
$A=mA_*$ as in Lemma~\ref{lem:vanish} determines the contact
divisor $(J+A)|_{B_0}$. Lemma~\ref{lem:contact} gives the cover
$\nu$ and Proposition~\ref{prop:lift} gives the section $s_0$.

Since $\eta$ is an isomorphism over $\Sigma$, we can prescribe
$s_\varphi|_\Sigma$ along the marked sections. We consider the
relative scheme $H$ parametrizing sections $s$ of $\ell$ over
$W_a$ with $s|_{P_a}=s_\varphi|_{P_a}$ \cite[\S4(c)]{Gro61}.
As $P_0\subset J$, we have $[s_0]\in H$.

For a small extension of local Artinian $k$-algebras with kernel
$K$, smoothness of $\ell$ along $s_0(W_0)$ gives local lifts
with the prescribed values \cite[Tag~02H6]{Sta}. Their differences
on overlaps vanish along $P_0$, so the obstruction to gluing lies
in $H^1(W_0,\cE(-P_0))\otimes_k K=0$ by Lemma~\ref{lem:vanish}.
Thus $H\to\A^1$ is smooth at $[s_0]$ \cite[Tag~02HX]{Sta}.

A general deformation $s$ of $s_0$ in $H$ therefore lies over
some $a\ne0$. On $W_a\simeq B$, the map $g=\psi\circ s$ satisfies
$g(p_i)=\varphi(\sigma_i(a))=y_i$ by \eqref{eq:axes}. Since
$g(p_1)\in U$, the divisor $g^*D$ is effective. Its degree is
$\deg u_0^*\cO_Y(D)=0$ by constancy of degree and
Lemma~\ref{lem:contact}, so $g(B)\subset U$. Over $W_a$ the
blowup is an isomorphism. Lemma~\ref{lem:vanish} and
semicontinuity give $H^1(B,g^*T_U(-2P_a))=0$, so every line
summand of $g^*T_U$ has degree at least $2r-1>0$.
\end{proof}

\begin{proof}[Proof of Corollary~\ref{cor:jets}]
Let $B=\PP^1$ and $F=\sum_i d_i[p_i]$. We first prove the extension
assertion with the degree bound. We specialize the given jets to
constant jets so that Theorem~\ref{thm:main} applies to their values.

Let $z$ be an affine coordinate on $B$ with pole $\infty\notin F$.
Scaling the local parameters at the $p_i$ gives a family of
endomorphisms $\mu_c$ of $F$ and hence a family of jets
\begin{equation*}
 \mu_c^*(z-z(p_i))=c(z-z(p_i))\quad\text{on }d_i[p_i],\qquad
 \tau_c=\tau\circ\mu_c\quad(c\in\A^1).
\end{equation*}
On each $d_i[p_i]$, $\tau_0$ is constant with value $\tau(p_i)$.
For $c\ne0$ we recover $\tau$ from $\tau_c$ by composing with
$\mu_{1/c}$.

Every $\mu_c$ extends to a morphism $B\to B$ of any degree
$e\ge\deg F$. Indeed, restriction of sections of $\cO_B(e[\infty])$
to $F\amalg\{\infty\}$ is surjective since
$H^1(B,\cO_B((e-1)[\infty]-F))=0$. A section restricting to $\mu_c^*z$ on $F$
and nonzero at $\infty$ gives a rational function with pole divisor
$e[\infty]$, as required.

By Theorem~\ref{thm:main} there is a very free $v\colon B\to U$
with $v(p_i)=\tau(p_i)$. If $\nu_0\colon B\to B$ extends $\mu_0$
and $\deg\nu_0\ge\deg F$, then $w=v\circ\nu_0$ extends $\tau_0$.
Every line summand of $w^*T_U$ has degree at least $\deg F$, so
$H^1(B,w^*T_U(-F))=0$.

We claim that restriction $\Hom(B,U)\to\Hom(F,U)$ is smooth at $[w]$.
As in Lemma~\ref{lem:specialize}, $\Hom(B,U)$ is smooth at $[w]$.
For a small extension $R'\to R$ of local Artinian $k$-algebras,
a map $F_R\to U$ lifts to $F_{R'}$ by smoothness of $U$, since
$F_{R'}=F\times\operatorname{Spec}R'$ is a disjoint union of local
Artinian schemes
\cite[Tag~02H6]{Sta}. Thus $\Hom(F,U)$ is smooth at $[\tau_0]$.
First-order deformations of a map $u$ to $U$ are sections of
$u^*T_U$. Hence the differential of restriction at $[w]$ is
\begin{equation*}
 H^0(B,w^*T_U)\longrightarrow H^0(F,\tau_0^*T_U).
\end{equation*}
It is surjective since $H^1(B,w^*T_U(-F))=0$, proving the claim.

Since very freeness is open, the restrictions of very free maps
contain an open neighborhood of $[\tau_0]$. Its inverse image in
$\A^1$ contains some $c\ne0$. Thus $\tau_c$ extends to a very free
$w'\colon B\to U$. For an extension $\nu\colon B\to B$ of $\mu_{1/c}$
of degree at least $\max\{m,\deg F\}$, we obtain $g=w'\circ\nu$ with
\begin{equation*}
 g|_F=\tau_c\circ\mu_{1/c}=\tau,\qquad g^*T_U=\nu^*(w'^*T_U).
\end{equation*}
Every line summand of $g^*T_U$ therefore has degree at least $m$.

If $\dim U>0$, we apply the assertion just proved to $F+2[q]$ for
$q\in B\setminus F$. On $2[q]$ we prescribe a point $u\in U(k)$
and a nonzero linear map $T_qB\to T_uU$. Then $dg_q\ne0$, so $dg$
is nonzero at the generic point. Over the smooth locus of
$g(B)_{\red}$ this gives separability by \cite[Tag~0C1C]{Sta}.
If $U$ is a point, $k(B)/k$ is separable and the degree condition
is vacuous.
\end{proof}

\bibliographystyle{amsalpha}
\bibliography{references}
\end{document}